\documentclass[11pt,a4paper]{amsart}
\usepackage[T1]{fontenc}
\usepackage{lmodern,amsmath,amssymb}
\usepackage[hmargin=27mm,vmargin=24mm]{geometry}
\usepackage{tikz}
\usepackage{float}
\usepackage{todonotes}
\usetikzlibrary{arrows.meta}
\usepackage[hidelinks]{hyperref}

\newif\ifshowvalidation
\newif\ifvalidationinline

\newcommand{\ValidationMarkersMargin}{\showvalidationtrue\validationinlinefalse}

\ValidationMarkersMargin
\newcommand{\leanrepo}{https://github.com/janhubicka/lean-equipartitions}
\newcommand{\leancommit}{c711122741a9820f458fa44e19a5f09bb064bd83}

\newcommand{\ValidationLink}[6]{%
  \ifshowvalidation
    \ifvalidationinline
      \todo[inline,color=#3]{\textbf{#1.}\enspace
        \href{#5}{\textbf{Lean statement}}\enspace\nolinkurl{#6}}%
    \else
      \marginpar{\raggedright\href{#5}{%
        \textcolor{#2}{\sffamily\bfseries\scriptsize #4}}}%
    \fi
  \fi
}
\newcommand{\ValidationVerified}[2]{%
  \ValidationLink{Verified Lean statement}{green!45!black}{green!9}%
    {Lean\,\ensuremath{\checkmark}}{#1}{#2}}

\newcommand{\leanverifiedat}[3]{%
  \ValidationVerified{\leanrepo/blob/\leancommit/#1\#L#2}{#3}}

\newtheorem{theorem}{Theorem}
\newtheorem{lemma}[theorem]{Lemma}
\newtheorem{corollary}[theorem]{Corollary}
\newtheorem{fact}{Fact}
\theoremstyle{remark}
\newtheorem*{remark}{Remark}
\newtheorem{observation}[theorem]{Observation}
\theoremstyle{definition}
\newtheorem{definition}{Definition}

\newcommand{\Eq}{\mathcal E}
\newcommand{\Hq}{\mathcal E^{=}}
\DeclareRobustCommand{\conc}{\mathbin{{}^{\frown}}}
\newcommand{\id}{\mathrm{id}}
\newcommand{\Var}{\operatorname{Var}}

\title[Homogeneous dual Ramsey and Hales--Jewett theorems]{The homogeneous dual Ramsey theorem via\\Hales--Jewett with prescribed variable density}
\author{Jan Hubi\v cka}
\address[J.H.]{Charles University, Faculty of Mathematics and Physics,
Department of Applied Mathematics (KAM), Prague, Czech Republic}
\email{hubicka@kam.mff.cuni.cz}
\author{Mat\v ej Kone\v cn\'y}
\address[M.K.]{Charles University, Faculty of Mathematics and Physics,
Department of Applied Mathematics (KAM), Prague, Czech Republic}
\email{matej@kam.mff.cuni.cz}
\author{Miodrag Soki\'c}
\author{Stevo Todor\v{c}evi\'{c}}
\address[S.T.]{Department of Mathematics,
University of Toronto, Canada; Institut de Math\'ematiques de Jussieu,
CNRS, Paris, France; and Matemati\v{c}ki institut, SANU, Belgrade, Serbia}
\email{stevo@math.toronto.edu}
\email{stevo.todorcevic@imj-prg.fr}
\email{stevo.todorcevic@sanu.ac.rs}
\thanks{J.H. and M.K. were supported by project 25-15571S of the Czech Science
Foundation (GA\v CR) and by a project that has received funding from the
European Research Council (ERC) under the European Union's Horizon 2020
research and innovation programme (grant agreement no.~810115, DYNASNET).
S.T. acknowledges support from
NSERC (455916), CNRS (UMR 7586) and SFRS (7750027--SMART)}
\date{12 December 2026}
\begin{document}
\maketitle

\setcounter{tocdepth}{1}
\tableofcontents

\section{Introduction}

Suppose we color the partitions of a finite set into $k$ classes
of equal size. Can we partition the set into $m$ equal classes so
that all ways of merging them into $k$ equal classes give the same
color? For any fixed number of colors this is possible on a
suitable finite set whenever $k$ divides $m$. This answers
Problem~7.3 of \cite{KST} and Problem~5.24 of \cite{FLMT}.
The reduction of \cite[Section~5]{KST} from homogeneous measure
algebras to measure algebras with prescribed atom measures
also gives the version with prescribed rational class proportions
when the classes are listed in order of their least elements.

Our approach is motivated by the dual partite construction of
Soki\'c and Todor\v cevi\'c~\cite[Section~4]{ST}. We prove a version
of the Hales--Jewett theorem with prescribed variable density,
then prove the homogeneous dual Ramsey theorem using a partite lemma.

\subsection{Hales--Jewett with prescribed variable density}

Identify each nonnegative integer $n$ with $\{0,\ldots,n-1\}$.
A word $w$ of length $n$ over an alphabet $A$ is an element
of $A^n$, regarded as a map $n\to A$. We write $w(j)$
for its letter at position $j<n$, $|w|=n$ for its length,
and $w\restriction k$ for its prefix of length $k\le n$.
Write $u\conc w$ for concatenation, regarding a single letter
as a word of length one.
An $\ell$-coloring is a map into $\ell=\{0,\ldots,\ell-1\}$.
A set is \emph{monochromatic} if the coloring is constant on it.
Let a finite group $G$ act on a finite nonempty set $A$ on the left. A \emph{group-variable word}, or
\emph{$G$-variable word}, is a word over
$A\sqcup\{\lambda_g:g\in G\}$. The symbols $\lambda_g$ are formal,
distinct for distinct $g$, and $\lambda$ denotes $\lambda_{1_G}$.
For $x\in A$, the evaluation $w[x]\in A^{|w|}$ is defined by
\[
 w[x](i)=
 \begin{cases}
 w(i),& w(i)\in A,\\
 gx,& w(i)=\lambda_g.
 \end{cases}
\]
For $|w|>0$ the \emph{variable density} of $w$ is
\[
 \delta(w)=\frac{|\{i<|w|:w(i)=\lambda_g\text{ for some }g\in G\}|}{|w|}.
\]
All formal variable symbols
count, even when two group elements act in the same way.
Write $\Var(G,n,\varepsilon)$ for the set of $G$-variable
words of length $n$ and variable density $\varepsilon$.
For the trivial group we obtain ordinary variable words.
We call a word monochromatic if all its evaluations have the same color.

Two points of $A$ are in the same \emph{orbit} if some element
of $G$ sends one to the other. The action is \emph{transitive}
if there is just one orbit. The \emph{regular action} is the
action of $G$ on itself by left multiplication.

\begin{theorem}[Hales--Jewett with prescribed variable density]\label{thm:dense}
\leanverifiedat{Equipartitions/HalesJewett/PrescribedDensity.lean}{339-L351}{Theorem 1 including both frequencies for every action}
Let a finite group $G$ act on a finite nonempty set $A$, and
let $0<\alpha<1$ be rational. For integers $\ell>0$ and $k\ge0$
there is an integer $N>k$ such that for every coloring
$\chi:A^N\to \ell$ and every $z\in A^k$ there is $w\in\Var(G,N,\alpha)$ with
\[
 w\restriction k=z,\qquad
 \chi(w[x])=\chi(w[y])\quad\text{whenever $x,y$ are in the same orbit}.
\]
One may require each formal symbol $\lambda_g$ to occur exactly
$\alpha N/|G|$ times and each constant $a\in A$ to occur
exactly $(1-\alpha)N/|A|$ times. If the action is transitive,
all evaluations have one color.
\end{theorem}

The variable positions must be allowed to depend on
the coloring. For a transitive action with $|A|>1$, coloring
by the letter at one position forces that position to be
constant in any monochromatic word.

\subsection{Homogeneous dual Ramsey theorem}

We use the notation of \cite[Section~5.6]{IRS}.
For positive integers $k,n$, let $\Eq_k(n)$ denote the
family of equivalence relations on $n$ with exactly $k$
classes, and write $E\le F$ if $E$ is coarser than $F$, that is, if
every $F$-class lies in an $E$-class. Write $[i]_E$ for the
$E$-class of $i$.
A partition in $\Eq_k(n)$ is \emph{homogeneous}, or an
\emph{equipartition}, if each class has size $n/k$. Put
\[
 \Hq_k(n)=\{E\in\Eq_k(n):(\forall i<n)\ |[i]_E|=n/k\},
 \qquad
 \Hq_k(n)\restriction E=\{F\in\Hq_k(n):F\le E\}.
\]
We use the analogous coarsening notation for other
families of equivalence relations.

\begin{theorem}\label{thm:main}
\leanverifiedat{Equipartitions/Homogeneous.lean}{22-L127}{Direct partite proof of the homogeneous dual Ramsey theorem, all rigid coarsenings}
For positive integers $k,\ell,m$ with $k\mid m$ there is a multiple
$N>m$ of $m$ such that every coloring $\chi:\Hq_k(N)\to \ell$ admits
$E\in\Hq_m(N)$ with $\Hq_k(N)\restriction E$ monochromatic.
\end{theorem}

Dropping homogeneity and replacing divisibility by $k\le m$
gives the finite dual Ramsey theorem (Fact~\ref{fact:dual-ramsey}).

\subsection{Proof strategy}\label{sec:proof-strategy}

Even over two letters, we cannot guarantee a monochromatic
ordinary variable word of fixed positive density independently
of the number of colors. For
$\varepsilon>0$ and an integer $L>1/\varepsilon$, color a binary
word $x$ of length $n$ by $\lfloor L|x^{-1}(1)|/n\rfloor$.
Changing at least $\varepsilon n$ zeros to ones changes this color.
Allowing a variable to exchange $0$ and $1$ lets us change letters
in both directions. By the pigeonhole principle, two distinct
coordinate projections on a sufficiently large binary cube have the same color.
They differ at exactly half of the positions, yielding density
$1/2$ (Lemma~\ref{lem:disjoint}).

We adapt the alphabet-reduction argument of Shelah
\cite[Section~1]{Shelah}, as presented in
\cite[Section~2.6, Theorems~12--13]{GRS} (see also \cite{Nilli,DK}).
By the standard product argument we choose blocks from right
to left so that changing an input within a specified class leaves the
color unchanged, whatever the other inputs. The resulting
coloring depends only on the classes, and we can apply induction
to it with the same number of colors. P\'alv\"olgyi's
construction \cite[Section~3]{Palvolgyi} lets us identify two
letters in this way. This gives a positive density for every
finite group acting on itself by left multiplication.
We then replace a fixed fraction of the remaining constant
positions by variables at each step, until we exceed the desired
density. Adding constant positions gives the exact proportion.

To prove Theorem~\ref{thm:main}, we use the ordinary dual Ramsey theorem
on an initial segment containing all parameters. One
application of Theorem~\ref{thm:dense} makes the color of each
extension using no new letters depend only on its initial
segment and its content.
We then complete the parameters to the desired multiplicities.
The partite lemma (Lemma~\ref{lem:focus}), using complete blocks and
padding, gives the homogeneous dual Ramsey theorem.

\section{Preliminaries}\label{sec:preliminaries}

We freely identify tuples of words of prescribed lengths with their concatenations.
For a map $f:U\to V$, its kernel is the equivalence relation
\[
 \ker f=\{(x,y)\in U^2:f(x)=f(y)\}.
\]
For an equivalence relation $R$ on $X$, write
$\pi_R:X\to X/R$ for the map $x\mapsto[x]_R$. The maximal
equivalence relation on $X$ is $X\times X$.

The \emph{canonical class map} $e_E:n\to k$ of $E\in\Eq_k(n)$
numbers the classes in order of their least elements
\cite[(5.47)]{IRS}. Thus $\ker e_E=E$. Write $E\restriction d$
for the restriction of $E$ to the initial segment $d\le n$.
If every class meets $d$, then
$e_E\restriction d=e_{E\restriction d}$.
A surjection $\pi:N\to n$ is \emph{uniform} if
$|\pi^{-1}(i)|=N/n$ for every $i<n$. Given a uniform
surjection $\pi:N\to n$ and a map $x:n\to k$, we have for every $a<k$
\[
 |(x\circ\pi)^{-1}(a)|=(N/n)|x^{-1}(a)|.
\]
If $\pi(i)=i$ for every $i<d$, then
$(x\circ\pi)\restriction d=x\restriction d$.

For a word $u\in A^n$, its \emph{content} is the map
$\operatorname{cont}(u):A\to\{0,\ldots,n\}$ given by
\[
 \operatorname{cont}(u)(a)=|u^{-1}(a)|\qquad(a\in A).
\]
Its \emph{rearrangement class} is
\[
 O(u)=\{z\in A^n:\operatorname{cont}(z)=\operatorname{cont}(u)\}.
\]
The symmetric group $S_n$ on $n$ acts on $A^n$ on the left by
permuting coordinates, $(\sigma z)(i)=z(\sigma^{-1}(i))$. Its
orbits are the rearrangement classes.
We call the equivalence relation of belonging to the same
orbit the \emph{orbit relation}.

The finite dual Ramsey theorem is the only external Ramsey theorem
used in the proofs of Theorems~\ref{thm:dense} and~\ref{thm:main}.

\begin{fact}[Finite dual Ramsey theorem {\cite[Theorem~5.73]{IRS}}]\label{fact:dual-ramsey}
\leanverifiedat{Equipartitions/Dual.lean}{293-L304}{Finite dual Ramsey in class-map form}
For all positive integers $k,\ell,m$ with $k\le m$ there is
$d\ge m$ such that every coloring $c:\Eq_k(d)\to \ell$
admits an $E\in\Eq_m(d)$ for which $\Eq_k(d)\restriction E$
is monochromatic.
\end{fact}

\section{Proof of Hales--Jewett with prescribed variable density}\label{sec:hj-proof}

\subsection{Insensitivity and composition}\label{sec:two}

Let $X,A$ be finite nonempty sets and let $\mathcal F$ be a
nonempty finite family of maps $X\to A$, allowing different names
for the same map. An \emph{$\mathcal F$-variable word} is a word
over the disjoint union $A\sqcup\{\lambda_f:f\in\mathcal F\}$,
where $\lambda_f$ is the formal symbol for the map named $f$.
For $x\in X$ the evaluation of such a word is defined by
\[
 w[x](i)=
 \begin{cases}
 w(i),& w(i)\in A,\\
 f(x),& w(i)=\lambda_f.
 \end{cases}
\]
As before, the variable density $\delta(w)$ of a nonempty word $w$
is the proportion of positions occupied by variable symbols.
A symbol $\lambda_f$ counts even if $f$ is a constant map.
For $n\ge1$ and $\varepsilon\in[0,1]$, let
\[
 \Var(\mathcal F,n,\varepsilon)
 =\{w\in(A\sqcup\{\lambda_f:f\in\mathcal F\})^n:
                  \delta(w)=\varepsilon\}.
\]
Here the alphabet $A$ is understood from the family $\mathcal F$.
For a group action, $\lambda_g$ is the symbol for the map
$x\mapsto gx$.

We work with products of $k$ words so that in Lemma~\ref{lem:composition}
we can choose all the inner blocks at once without increasing
the number of colors.

\begin{definition}[Insensitivity property]\label{def:relative-hj}
Let $R$ be an equivalence relation on $X$ and
$\varepsilon\in\mathbb Q\cap(0,1]$. The family $\mathcal F$ is
\emph{insensitive to $R$ at density $\varepsilon$} if for all
positive integers $k,\ell$ there is $N\ge1$ such that every coloring
$\chi:(A^N)^k\to \ell$ admits $w_i\in\Var(\mathcal F,N,\varepsilon)$
($i<k$) such that
\[
 \begin{gathered}
 (\forall (x_i)_{i<k},(y_i)_{i<k}\in X^k)\\
 [\,(\forall i<k)\ x_i R y_i
 \ \longrightarrow\
 \chi((w_i[x_i])_{i<k})=\chi((w_i[y_i])_{i<k})\,].
 \end{gathered}
\]
\end{definition}

\begin{lemma}[Product lemma]\label{lem:products}
\leanverifiedat{Equipartitions/HalesJewett/Products.lean}{112-L160}{Product lemma, including positive density and restricted constant alphabet}
The one-word case ($k=1$) of Definition~\ref{def:relative-hj}
implies insensitivity at the same density for all $k\ge1$.
\end{lemma}
\begin{proof}
Use the standard product argument, choosing the words from
right to left (cf.~\cite[Section~2.6, Theorem~12]{GRS}).
Choose successive lengths $n_i$ by the one-word assertion for
\[
 \ell^{|A|^{\sum_{j<i}n_j}|X|^{k-i-1}}
 \quad\text{colors}\qquad(i<k).
\]
Let $N$ be a common multiple of the $n_i$. Pull back the coloring
on $(A^N)^k$ by repeating each block to length $N$.
Choose $w_i\in\Var(\mathcal F,n_i,\varepsilon)$ from right to left
using the vector of colors over all earlier words and all
evaluations of the chosen later words. Changing one input
coordinate within its $R$-class preserves the color.
Repeating each $w_i$ to length $N$ preserves the density.
The same argument applies if we require only positive variable
density, or if the one-word assertion requires the constant
letters of the witnessing words to lie in a fixed subset of $A$.
\end{proof}

\begin{observation}
\leanverifiedat{Equipartitions/HalesJewett/Composition.lean}{104-L123}{Extension observation including the retained constant alphabet}
If $\mathcal F$ is insensitive to $R$ at density $\varepsilon$,
then the same holds for every extension of its maps to finite sets
$\widehat X\supseteq X$ and $\widehat A\supseteq A$, with the new
points of $\widehat X\setminus X$ forming singleton equivalence
classes. The constant letters can still be chosen in $A$.
\end{observation}
\begin{proof}
For one word, restrict the coloring to the original alphabet and
extend the map symbols of the witnessing $\mathcal F$-variable word.
The condition is vacuous on the new singleton classes.
Apply Lemma~\ref{lem:products} to obtain the assertion for all $k$.
\end{proof}

\begin{lemma}[Involution words]\label{lem:disjoint}
\leanverifiedat{Equipartitions/HalesJewett/Involution.lean}{94-L114}{Regular action of every group of order two at density one half}
The regular action of the two-element group $\{1,\tau\}$
on $\{0,1\}$ (with $\tau$ exchanging $0$ and $1$) is
insensitive to the maximal equivalence
at density $1/2$.
\end{lemma}

\begin{proof}
By Lemma~\ref{lem:products} it suffices to consider one word.
Let $\ell$ be a positive integer. Put $M=\ell+1$, $N=2^M$, and identify $N$ with $\{0,1\}^M$.
For each $i<M$, define the word $v_i\in\{0,1\}^N$ by
$v_i(z)=z(i)$ for every $z\in\{0,1\}^M$.
Given an $\ell$-coloring $\chi$ of $\{0,1\}^N$,
choose $i<j<M$ such that $\chi(v_i)=\chi(v_j)$.

\begin{figure}[H]
\centering
\begin{tikzpicture}[x=1mm,y=1mm,font=\small,
  figvar/.style={draw=blue!55!black,fill=blue!9},
  figconst/.style={draw=orange!75!black,fill=orange!13},
  figplain/.style={draw=black!65}]
  \node[anchor=east] at (-3,0) {$v_0$};
  \node[anchor=east] at (-3,-10) {$v_1$};
  \node[anchor=east] at (-3,-20) {$w$};
  \foreach \j/\first/\second/\letter/\sty in {
    0/0/0/0/figconst,1/0/0/0/figconst,
    2/0/1/{\lambda}/figvar,3/0/1/{\lambda}/figvar,
    4/1/0/{\lambda_\tau}/figvar,5/1/0/{\lambda_\tau}/figvar,
    6/1/1/1/figconst,7/1/1/1/figconst}{
    \foreach \y/\entry/\rowstyle in {
      0/\first/figplain,-10/\second/figplain,-20/\letter/\sty}{
      \path[\rowstyle] ({11*\j},{\y-3.5}) rectangle ({11*\j+10},{\y+3.5});
      \node at ({11*\j+5},\y) {$\entry$};
    }
  }
\end{tikzpicture}
\caption{Combining $v_0$ and $v_1$ into $w$, with $w[0]=v_0$,
$w[1]=v_1$ and $\delta(w)=1/2$. Blue: variable positions of $w$;
orange: constant positions.}
\label{fig:involution}
\end{figure}
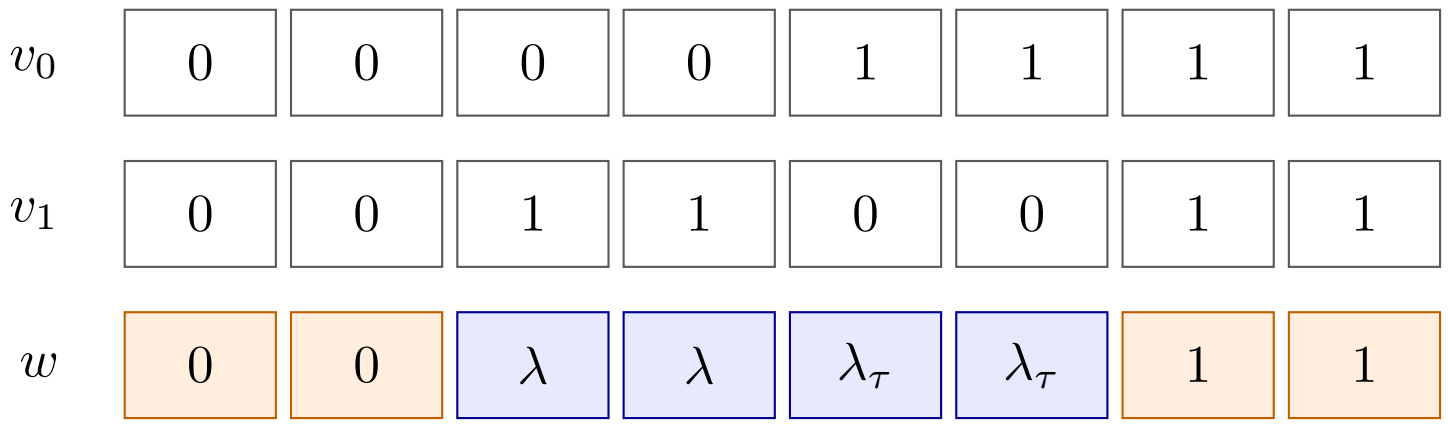

Define the $\{1,\tau\}$-variable word $w$ for $z\in\{0,1\}^M$ by
\[
 w(z)=
 \begin{cases}
  0,& z(i)=z(j)=0,\\
  1,& z(i)=z(j)=1,\\
  \lambda,& z(i)=0,\ z(j)=1,\\
  \lambda_\tau,& z(i)=1,\ z(j)=0.
 \end{cases}
\]
Then $w[0]=v_i$ and $w[1]=v_j$. Each of the four patterns
$(z(i),z(j))$ occurs at exactly $N/4$ positions, so
$\delta(w)=1/2$ (Figure~\ref{fig:involution}).
\end{proof}

\begin{observation}[Relabeling and composition with maps]
\leanverifiedat{Equipartitions/HalesJewett/Composition.lean}{52-L59}{Relabeling at the same density}
Suppose $\mathcal F$ is insensitive to $R$ on $X$ at density
$\varepsilon$. Let $\theta:X'\to X$ and $\eta:A\to A'$ be maps
between finite nonempty sets. If $\mathcal F'$ is a finite family
of maps $X'\to A'$ such that
\[
 \{\eta\circ f\circ\theta:f\in\mathcal F\}\subseteq\mathcal F'
\]
(as maps, regardless of their formal names), then $\mathcal F'$
is insensitive at density $\varepsilon$ to the relation $R'$ on $X'$
given by
\[
 x\,R'\,y\quad\Longleftrightarrow\quad\theta(x)\,R\,\theta(y).
\]
(In particular, adding maps or renaming symbols preserves
insensitivity at the same density.)
\end{observation}

We write $hf$ for $h\circ f$. In a family of composites we
keep the pair $(h,f)$ as the name of $hf$.

\begin{lemma}[Composition lemma]\label{lem:composition}
\leanverifiedat{Equipartitions/HalesJewett/Composition.lean}{183-L190}{Composition through the quotient, with product density}
Let $X,Y,A$ be finite nonempty sets, let $\mathcal F$ and
$\mathcal H$ be finite nonempty families of maps $X\to Y$
and $Y\to A$, respectively, let $R$ and $S$ be equivalence
relations on $Y$ and $X$, respectively, and let
$\varepsilon,\beta\in\mathbb Q\cap(0,1]$.

If $\mathcal H$ is insensitive to $R$ at density $\varepsilon$
and $\{\pi_R f:f\in\mathcal F\}$ is insensitive to $S$ at
density $\beta$, then $\{hf:h\in\mathcal H,\ f\in\mathcal F\}$
is insensitive to $S$ at density $\beta\varepsilon$.
In the family $\{\pi_R f:f\in\mathcal F\}$, the symbols
$\lambda_{\pi_R f}$ retain the names $f$, so they are distinct
for distinct names $f$ even if the maps $\pi_R f$ coincide.
\end{lemma}

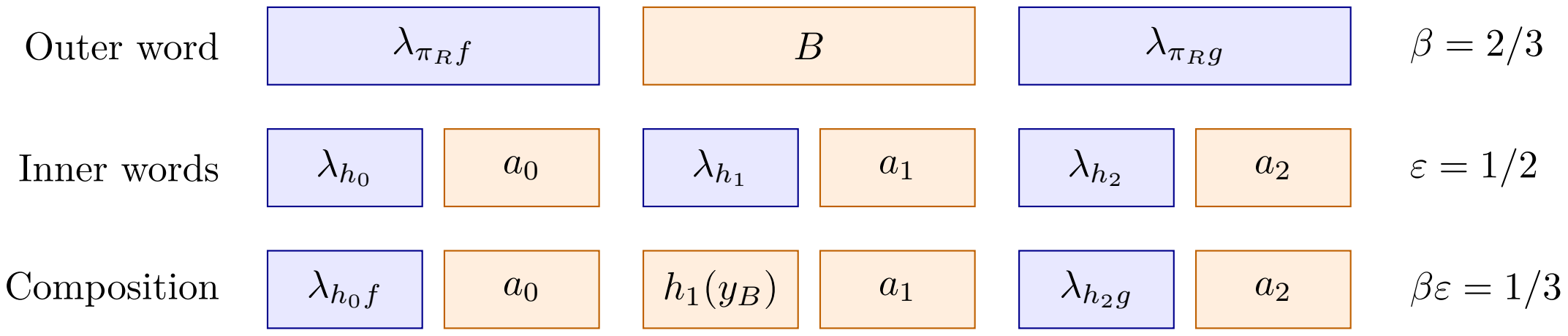
\begin{figure}[H]
\centering
\begin{tikzpicture}[x=1mm,y=1mm,font=\small,
  figvar/.style={draw=blue!55!black,fill=blue!9},
  figconst/.style={draw=orange!75!black,fill=orange!13}]
  \node[anchor=east] at (-3,0) {Outer word};
  \node[anchor=east] at (-3,-11) {Inner words};
  \node[anchor=east] at (-3,-22) {Composition};
  \node[anchor=west] at (102,0) {$\beta=2/3$};
  \node[anchor=west] at (102,-11) {$\varepsilon=1/2$};
  \node[anchor=west] at (102,-22) {$\beta\varepsilon=1/3$};
  \foreach \x/\letter/\sty in {
    0/{\lambda_{\pi_R f}}/figvar,34/B/figconst,
    68/{\lambda_{\pi_R g}}/figvar}{
    \path[\sty] (\x,-3.5) rectangle ({\x+30},3.5);
    \node at ({\x+15},0) {$\letter$};
  }
  \foreach \x/\inner/\innerstyle/\result/\resultstyle in {
    0/{\lambda_{h_0}}/figvar/{\lambda_{h_0f}}/figvar,
    16/{a_0}/figconst/{a_0}/figconst,
    34/{\lambda_{h_1}}/figvar/{h_1(y_B)}/figconst,
    50/{a_1}/figconst/{a_1}/figconst,
    68/{\lambda_{h_2}}/figvar/{\lambda_{h_2g}}/figvar,
    84/{a_2}/figconst/{a_2}/figconst}{
    \path[\innerstyle] (\x,-14.5) rectangle ({\x+14},-7.5);
    \node at ({\x+7},-11) {$\inner$};
    \path[\resultstyle] (\x,-25.5) rectangle ({\x+14},-18.5);
    \node at ({\x+7},-22) {$\result$};
  }
\end{tikzpicture}
\caption{Composition of variable words, with $y_B\in B$ a fixed
representative of the constant class $B$.}
\label{fig:composition}
\end{figure}

\begin{proof}
Let $k,\ell$ be positive integers. Choose the outer length $m$
by insensitivity of $\{\pi_R f:f\in\mathcal F\}$ at density
$\beta$ for $k$ words and $\ell$ colors, and the inner length
$n$ by insensitivity of $\mathcal H$ at density $\varepsilon$
for $km$ words and $\ell$ colors. Put $N=mn$.
Given a coloring $\chi:(A^N)^k\to\ell$, use the insensitivity
of $\mathcal H$ to choose $km$ words
$v_{i,j}\in\Var(\mathcal H,n,\varepsilon)$ ($i<k$, $j<m$).
Here we identify $(A^n)^{km}$ with $(A^N)^k$ by concatenating
the $m$ blocks for each $i<k$.
For every $B\in Y/R$ fix a representative $y_B\in B$.
Define $\widehat\chi:((Y/R)^m)^k\to\ell$ by
\[
 \widehat\chi((b_i)_{i<k})
 =\chi((v_{i,j}[y_{b_i(j)}])_{i<k,j<m}),
\]
using the same identification. By the choice of the words
$v_{i,j}$, the color does not depend on the choice of representatives.
Apply insensitivity at density $\beta$ to $\widehat\chi$ to obtain
words $u_i\in\Var(\{\pi_R f:f\in\mathcal F\},m,\beta)$ ($i<k$).

For every $f\in\mathcal F$, let $v_{i,j}^{f}$ be the word obtained
from $v_{i,j}$ by replacing every symbol $\lambda_h$ by
$\lambda_{hf}$ and leaving the constant letters unchanged. Thus
\[
 v_{i,j}^{f}[x]=v_{i,j}[f(x)]\qquad(x\in X).
\]
For $i<k$ and $j<m$ put
\[
 t_{i,j}=
 \begin{cases}
 v_{i,j}^{f},&u_i(j)=\lambda_{\pi_R f},\\
 v_{i,j}[y_B],&u_i(j)=B\in Y/R,
 \end{cases}
\]
and put $w_i=t_{i,0}\conc\cdots\conc t_{i,m-1}$
(Figure~\ref{fig:composition}).
Exactly $\beta m$ of the blocks of $w_i$ have variable density
$\varepsilon$ and the others are constant, so
$w_i\in\Var(\{hf:h\in\mathcal H,\ f\in\mathcal F\},N,
\beta\varepsilon)$.

For every $(x_i)_{i<k}\in X^k$, the word $t_{i,j}[x_i]$
is the evaluation of $v_{i,j}$ at a representative of the class
$u_i[x_i](j)$. Hence
\[
 \chi((w_i[x_i])_{i<k})=\widehat\chi((u_i[x_i])_{i<k}).
\]
The required insensitivity follows from the choice of the words
$u_i$.
\end{proof}

\subsection{Positive variable density}\label{sec:matching}

We now establish the existence of a positive density independent of the number of colors and the number of words.

\begin{definition}[Good families and actions]\label{def:good}
A family $\mathcal F$ of maps $X\to A$ is \emph{good} if
it is insensitive to the maximal equivalence $X\times X$
at some rational density $\varepsilon\in(0,1]$. A finite group
action on $X$ is \emph{good} if its family of maps $X\to X$
(so $A=X$) is insensitive to the orbit equivalence relation
at some such density.
When needed we specify the density at which it is good.
\end{definition}

\begin{corollary}[Combining and transferring actions]\label{cor:joins}
The following are consequences of Lemmas~\ref{lem:disjoint}
and~\ref{lem:composition} and the observation on relabeling.
Write $R\vee S$ for the equivalence generated by $R\cup S$.

\emph{Joins.}
\leanverifiedat{Equipartitions/HalesJewett/Composition.lean}{195-L221}{Join via the named family of composites}
 Suppose two groups act on the same set and are
insensitive to $R,S$ at densities $\varepsilon,\beta$,
respectively, and every element of the second group preserves $R$.
Then the group they generate is insensitive to $R\vee S$
at density $\varepsilon\beta$.

\emph{Unions.}
\leanverifiedat{Equipartitions/HalesJewett/Actions.lean}{55-L71}{Finite joins of invariant relations at product density}
 If an action is good on each member of a
partition of its domain into invariant subsets, at densities
$\varepsilon_i$, then it is good on the whole domain
at density $\prod_i\varepsilon_i$.

\emph{Transfer.}
\leanverifiedat{Equipartitions/HalesJewett/Actions.lean}{143-L163}{Regular-action transfer and exact orbit-power density}
 If the regular action of $G$ is good at
density $\varepsilon$, then every transitive action of $G$ is
good at density $\varepsilon$, and every action of $G$ on
a set with $q$ orbits is good at density $\varepsilon^q$.

\emph{Products.}
\leanverifiedat{Equipartitions/HalesJewett/Actions.lean}{169-L212}{Product of good actions}
 The product of good actions of $G$ on $X$
and $H$ on $Y$ is good. In particular, if the regular actions
of $G,H$ are good, so is the regular action of $G\times H$.

\emph{Involutions.}
\leanverifiedat{Equipartitions/HalesJewett/Involution.lean}{134-L161}{Insensitivity of every involution action}
 Every involution action is good.
\end{corollary}
\begin{proof}
For joins, since the second group preserves $R$, its maps
composed with $\pi_R$ on the left are constant on $R$-classes.
Thus the resulting family's insensitivity to $S$ also gives
insensitivity to $R\vee S$. Compose with the
first group by Lemma~\ref{lem:composition}; the resulting
maps belong to the generated group.

For unions, extend the property on each invariant subset to
the full action by the observation following
Lemma~\ref{lem:products}, with singleton classes outside that subset. Join these
invariant relations.

For transfer, on an orbit $Gx_0$ take $\eta(g)=gx_0$
and a section $\theta$ of $\eta$. The maps $\eta g\theta$
are the action maps on the orbit. The observation on relabeling
gives the same density; apply unions for all orbits.

For products, the coordinate actions on $X\times Y$ are
good by unions, since each acts on invariant copies of its
original domain. The actions commute, so joins give goodness
of the product action.

Finally, the regular action of $S_2$ is good at density
$1/2$ by Lemma~\ref{lem:disjoint}; apply transfer.
\end{proof}

For related orbitwise Ramsey properties and group-action
arguments in Euclidean Ramsey theory see K\v{r}\'{\i}\v{z}~\cite{Kriz}
and Kanellopoulos and Karamanlis~\cite{KK}.
Rearrangement classes also occur in the block sets conjecture
\cite[Section~2]{LRW}, including words with repeated letters
such as $\mathtt{112233}$ \cite[Section~1]{ILW}.
Our induction adapts the proof of \cite[Lemma~3.1]{Palvolgyi}.

\begin{lemma}[Coordinate projections and symmetric groups]\label{lem:positive}
\leanverifiedat{Equipartitions/HalesJewett/Positive.lean}{359-L374}{Coordinate projections on the range alphabet and regular symmetric groups}
For every positive integer $n$ the following hold:
\begin{enumerate}
\item[(A)] for every finite alphabet $A$ and word $u\in A^n$, with
$C=\{u(j):j<n\}$, the coordinate projections $p_j:O(u)\to C$
($j<n$), given by $p_j(z)=z(j)$, form a good family
(for the maximal equivalence on $O(u)$);
\item[(B)] the regular action of $S_n$ is good.
\end{enumerate}
\end{lemma}

\begin{proof}
We prove (A) and (B) simultaneously by induction on $n$.
For $n=1$ both assertions are immediate.

To prove (A) for $n>1$, assuming both assertions for
smaller $n$, we use a further induction on $|C|$.
The case $|C|=1$ is trivial. By the observation on relabeling,
whenever (A) holds for $v$, the coordinate maps of any
map $X\to O(v)$ form a good family.

For the induction step we use the following construction
from \cite[Section~3]{Palvolgyi}.
Choose two distinct letters $a,b\in C$ and let $u'\in C^{n-2}$
be $u$ with one occurrence of each deleted.
To use induction on $n$, we would like to delete the $j$th letter of $z\in O(u)$. If we delete an $a$, what remains is a rearrangement of $b\conc u'$, and vice versa. This suggests putting the deleted letter in front of another copy of $u'$.

Put $Y=(C^{n-1})^2$. The positions of a pair $(w_0,w_1)\in Y$
form two blocks of length $n-1$. Let $K$ be the group of
permutations of these $2n-2$ positions generated by independent
permutations within the blocks and the exchange of the two blocks.

By induction and transfer, the action of
$S_{n-1}$ on $C^{n-1}$ is good, hence its product action
on $Y$ is good by products. The exchange involution is good
and preserves the product orbit equivalence, so joins
give goodness of $K$.

The orbit equivalence $R$ of the action of $K$ identifies two pairs precisely
when their unordered pairs of word contents (with multiplicity)
are equal. Define $J_j:O(u)\to Y$ by
\[
 J_j(z)=
 \bigl((z(0),\ldots,z(j-1),z(j+1),\ldots,z(n-1)),
 z(j)\conc u'\bigr).
\]

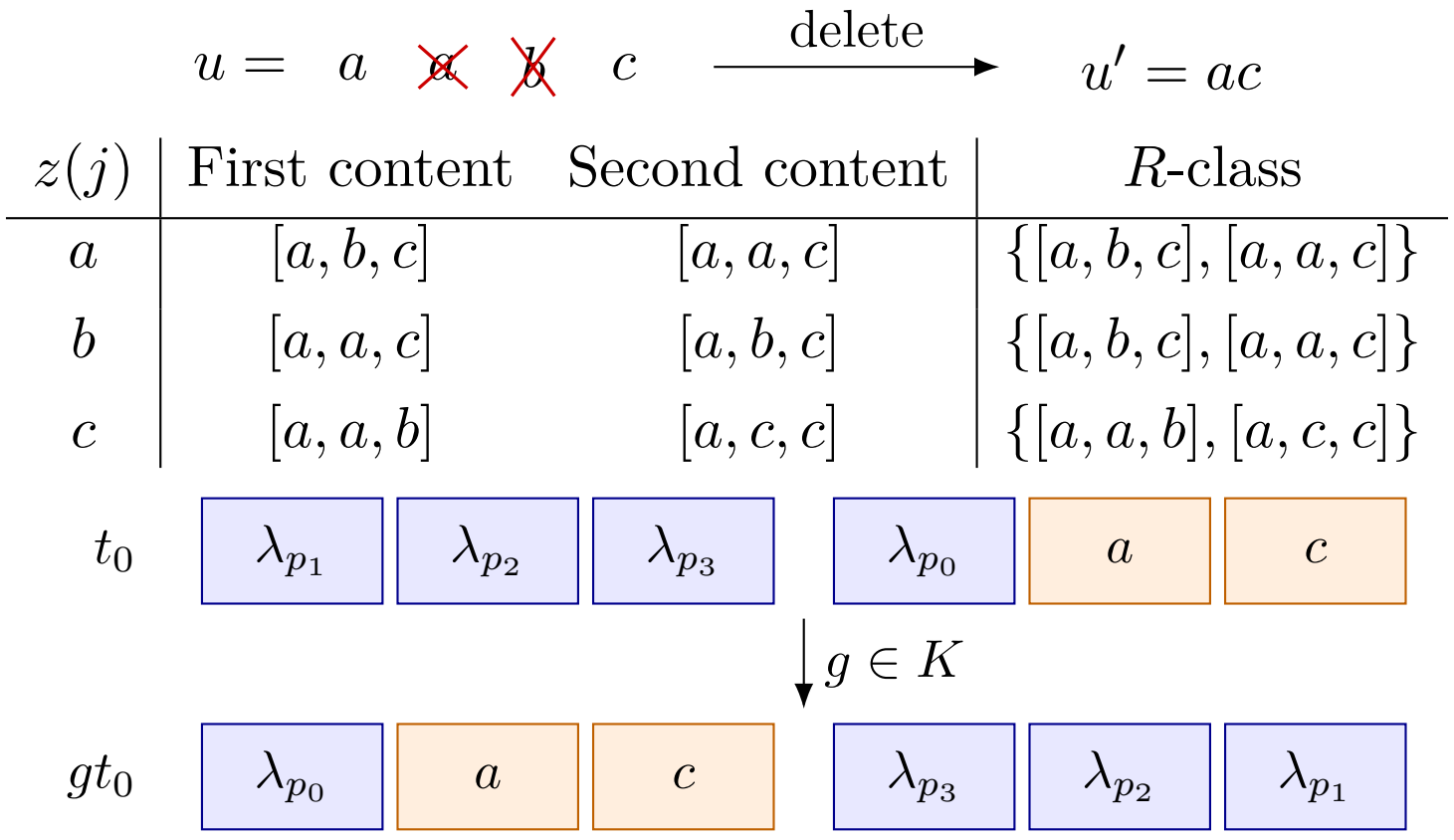
\begin{figure}[H]
\centering
\begin{tikzpicture}[x=1mm,y=1mm]
  \node[anchor=east] at (-3,0) {$u=$};
  \node[inner sep=1.5pt] at (0,0) {$a$};
  \node[inner sep=1.5pt] (da) at (6,0) {$a$};
  \node[inner sep=1.5pt] (db) at (12,0) {$b$};
  \node[inner sep=1.5pt] at (18,0) {$c$};
  \foreach \d in {da,db}{
    \draw[red!80!black,semithick] (\d.south west) -- (\d.north east)
      (\d.north west) -- (\d.south east);
  }
  \draw[-Latex] (24,0) -- node[above,font=\small] {delete} (43,0);
  \node[anchor=west] at (47,0) {$u'=ac$};
\end{tikzpicture}
\[
 \begin{array}{c|cc|c}
 z(j)&\text{First content}&\text{Second content}&R\text{-class}\\[2pt]\hline
 a &[a,b,c]&[a,a,c]&\{[a,b,c],[a,a,c]\}\\[4pt]
 b &[a,a,c]&[a,b,c]&\{[a,b,c],[a,a,c]\}\\[4pt]
 c &[a,a,b]&[a,c,c]&\{[a,a,b],[a,c,c]\}
 \end{array}
\]
\begin{tikzpicture}[x=1mm,y=1mm,font=\small,
  figvar/.style={draw=blue!55!black,fill=blue!9},
  figconst/.style={draw=orange!75!black,fill=orange!13}]
  \node[anchor=east] at (-3,0) {$t_0$};
  \node[anchor=east] at (-3,-15) {$gt_0$};
  \foreach \x/\entry/\sty/\result/\resultstyle in {
    0/{\lambda_{p_1}}/figvar/{\lambda_{p_0}}/figvar,
    13/{\lambda_{p_2}}/figvar/a/figconst,
    26/{\lambda_{p_3}}/figvar/c/figconst,
    42/{\lambda_{p_0}}/figvar/{\lambda_{p_3}}/figvar,
    55/a/figconst/{\lambda_{p_2}}/figvar,
    68/c/figconst/{\lambda_{p_1}}/figvar}{
    \path[\sty] (\x,-3.5) rectangle ({\x+12},3.5);
    \node at ({\x+6},0) {$\entry$};
    \path[\resultstyle] (\x,-18.5) rectangle ({\x+12},-11.5);
    \node at ({\x+6},-15) {$\result$};
  }
  \draw[-Latex] (40,-4.5) -- node[right] {$g\in K$} (40,-10.5);
\end{tikzpicture}
\caption{Identification of $a,b$ and permutation of $t_0$.
Brackets denote multisets.}
\label{fig:split-letter}
\end{figure}

For $c\in C$ let $[c]$ denote the content of the one-letter word $c$.
Identifying $Y/R$ with the unordered pairs of contents, put
\[
 \rho(c)=\{\operatorname{cont}(u)-[c],\operatorname{cont}(u')+[c]\}.
\]
Thus $\pi_R J_j=\rho p_j$. Since
$\operatorname{cont}(u)=\operatorname{cont}(u')+[a]+[b]$,
the two contents are exchanged when $c$ changes from $a$ to $b$,
so $\rho(a)=\rho(b)$ (Figure~\ref{fig:split-letter}).
Consequently $\rho\circ u$ uses fewer letters than $u$.
Apply (A) to $\rho\circ u$ and precompose its coordinate
projections with $z\mapsto\rho\circ z$ from $O(u)$ to
$O(\rho\circ u)$. This gives goodness of $\{\pi_R J_j:j<n\}$.
Lemma~\ref{lem:composition} gives a good family
$\mathcal F=\{gJ_j:g\in K,\ j<n\}$ on $O(u)$ with values in $Y$.
Let $\varepsilon>0$ witness its goodness and identify $Y$ with
$C^{2n-2}$ by concatenating the two components.
For every $j<n$, put
\[
 t_j=\lambda_{p_0}\conc\cdots\conc\lambda_{p_{j-1}}
 \conc\lambda_{p_{j+1}}\conc\cdots\conc\lambda_{p_{n-1}}
 \conc\lambda_{p_j}\conc u'.
\]
Then $t_j[z]=J_j(z)$ under this identification.
For every $g\in K$, permuting the positions of $t_j$ by $g$
gives a word $gt_j$ satisfying
\[
 (gt_j)[z]=gJ_j(z)\qquad(z\in O(u)).
\]

Given an $\mathcal F$-variable word $w$ of length $N$ and density
$\varepsilon$, replace every symbol $\lambda_{gJ_j}$ by the word
$gt_j$ and every constant letter in $Y$ by its $2n-2$ letters.
The resulting $\{p_i:i<n\}$-variable word $v$ has length $(2n-2)N$
and satisfies $v[z]=w[z]$ under the identification of $Y^N$
with $C^{(2n-2)N}$. Each word $gt_j$ has exactly $n$ variable
positions, so $\delta(v)=\varepsilon n/(2n-2)$.
Thus every coloring of $C^{(2n-2)N}$ can be regarded as a coloring
of $Y^N$, and monochromatic evaluations of $w$ give monochromatic
evaluations of $v$. By Lemma~\ref{lem:products} this proves (A).

For (B), put $u=(0,\ldots,n-1)$. The action of $S_n$ on $O(u)$ is regular. Let $H\le S_n$
be the stabilizer of coordinate $0$. Since $H\cong S_{n-1}$,
its action on $O(u)$ is
good by induction and transfer, with orbit relation given by
$z(0)=z'(0)$. For each $j<n$, choose $\sigma_j\in S_n$ moving
coordinate $j$ to position $0$. Identify each $H$-orbit with
the common value of its first coordinate. Under this identification,
the maps $\sigma_j$ followed by the quotient map are the
coordinate projections from (A), so
Lemma~\ref{lem:composition} gives goodness of
$\{\tau\sigma_j:\tau\in H,\ j<n\}=S_n$.

\end{proof}

\begin{remark}
Kanellopoulos and Karamanlis \cite[Section~8 of the preprint]{KK}
consider the point stabilizer and a full cycle. Their extension
argument would need the stabilizer to be normal. Here (A) gives
the required insensitivity modulo its orbit equivalence.
\end{remark}

\begin{corollary}[Positive density]\label{cor:positive}
\leanverifiedat{Equipartitions/HalesJewett/Positive.lean}{379-L386}{Positive density for all finite groups}
The regular action of every finite group is good.
\end{corollary}

\begin{proof}
For a group $G=\{g_0,\ldots,g_{n-1}\}$ of order $n$, apply
Lemma~\ref{lem:positive}(A) to $u=(g_0,\ldots,g_{n-1})$.
Define $\theta:G\to O(u)$ by
$\theta(g)=(g_0g,\ldots,g_{n-1}g)$. The maps $p_j\circ\theta$
are precisely the regular action maps of $G$, so their
family is good.
\end{proof}

\subsection{Increasing the density}\label{sec:dense}

\begin{lemma}[Density amplification]\label{lem:match}
\leanverifiedat{Equipartitions/HalesJewett/Amplification.lean}{36-L86}{Amplification for the regular action}
Suppose the regular action of $G$ is insensitive
to the maximal equivalence on $G$ at density $\varepsilon$ and
satisfies the one-word case of insensitivity at density $\beta$.
Then it is insensitive at density $\beta+(1-\beta)\varepsilon$.
\end{lemma}

\begin{proof}
By Lemma~\ref{lem:products}, it suffices to prove the one-word
case. Put $B=G\sqcup\{\lambda_g:g\in G\}$.
For each $a\in B$ define a map $T_a:B\to B$ by
\[
 T_a(b)=
 \begin{cases}
 hg,& b=h\in G,\ a=g\in G,\\
 \lambda_{hg},& b=h\in G,\ a=\lambda_g,\ g\in G,\\
 b,& b\in B\setminus G.
 \end{cases}
\]
Here $hg$ is the group product and $\lambda_{hg}$ is a single
variable symbol, corresponding to the composition of the two
left multiplications.
For a word $v=(v_0,\ldots,v_{n-1})\in B^n$ put
$T_a(v)=(T_a(v_0),\ldots,T_a(v_{n-1}))\in B^n$.

For $a\in B$ and $h\in G$ put $b=a[h]$, regarding $a$ as a
one-letter word. Then for every $v\in B^n$ we have
\begin{equation}\label{eq:amplification-substitution}
 T_a(v)[h]=T_b(v[hb^{-1}]).
\end{equation}
Indeed, both sides send a constant $r\in G$ to $rb$ and a variable
$\lambda_r$ to $rh$.

Let $\ell$ be a positive integer. Choose $m$ by the one-word
hypothesis at density $\beta$ for $\ell$ colors, and choose $n$
by insensitivity at density $\varepsilon$ for $m$ words and
$\ell^{|G|^m}$ colors.
Put $N=nm$ and identify $(G^n)^m$ with $G^N$ by concatenation.
Given a coloring $\chi:G^N\to\ell$, define a coloring
$\widehat\chi:(G^n)^m\to\ell^{G^m}$ by
\[
 \begin{aligned}
 &\widehat\chi(w_0,\ldots,w_{m-1})(g_0,\ldots,g_{m-1})\\
 &\qquad=\chi(T_{g_0}(w_0)\conc\cdots\conc T_{g_{m-1}}(w_{m-1})).
 \end{aligned}
\]
Thus the new color records the original color for every choice
of right multiplications of the $m$ blocks. By insensitivity at
density $\varepsilon$, there are
$v_0,\ldots,v_{m-1}\in\Var(G,n,\varepsilon)$ such that
\[
 \begin{aligned}
 &\widehat\chi(v_0[h_0],\ldots,v_{m-1}[h_{m-1}])\\
 &\qquad=\widehat\chi(v_0[1_G],\ldots,v_{m-1}[1_G])
 \end{aligned}
\]
for every $h_0,\ldots,h_{m-1}\in G$.
Thus the inner evaluations can be changed independently without
changing the color, even after any fixed choice of right
multiplications of the blocks. This allows us to turn inner
constants into variables in the blocks corresponding to variable
positions of the outer word.

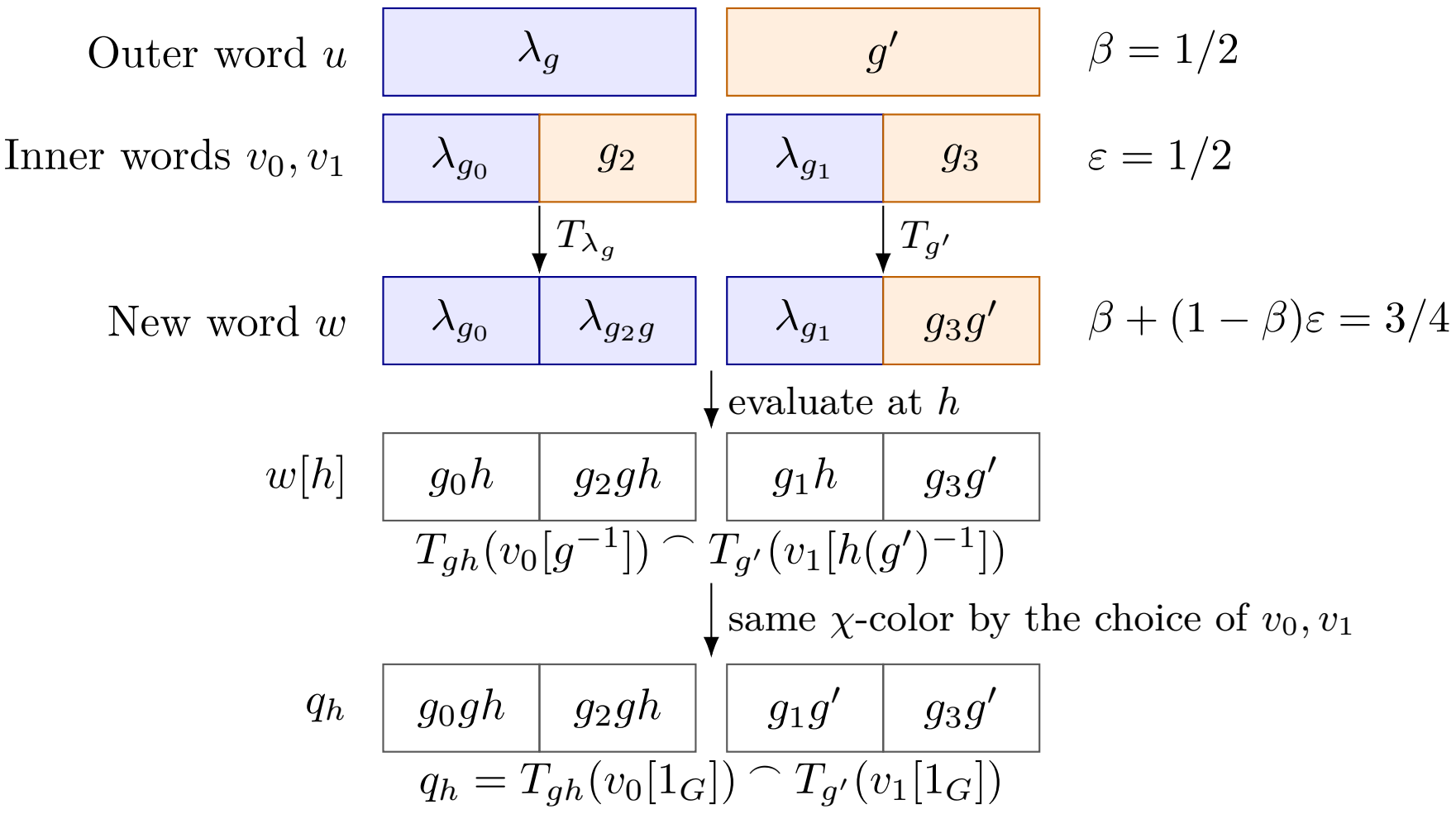
\begin{figure}[H]
\centering
\begin{tikzpicture}[
  x=1cm,y=1cm, font=\small, >=Latex,
  cell/.style={draw=black!65, minimum width=12.5mm,
    minimum height=7mm, inner sep=1pt},
  ampvariable/.style={cell,draw=blue!55!black,fill=blue!9},
  ampconstant/.style={cell,draw=orange!75!black,fill=orange!13},
  rowlabel/.style={anchor=east}]
  \node[rowlabel] at (-.15,0) {Outer word $u$};
  \node[anchor=west] at (5.5,0) {$\beta=1/2$};
  \node[ampvariable,minimum width=25mm] at (1.25,0) {$\lambda_g$};
  \node[ampconstant,minimum width=25mm] at (4,0) {$g'$};
  \node[rowlabel] at (-.15,-.85) {Inner words $v_0,v_1$};
  \node[anchor=west] at (5.5,-.85) {$\varepsilon=1/2$};
  \node[ampvariable] at (.625,-.85) {$\lambda_{g_0}$};
  \node[ampconstant] at (1.875,-.85) {$g_2$};
  \node[ampvariable] at (3.375,-.85) {$\lambda_{g_1}$};
  \node[ampconstant] at (4.625,-.85) {$g_3$};
  \draw[->] (1.25,-1.23) -- node[right,font=\footnotesize] {$T_{\lambda_g}$} (1.25,-1.78);
  \draw[->] (4,-1.23) -- node[right,font=\footnotesize] {$T_{g'}$} (4,-1.78);
  \node[rowlabel] at (-.15,-2.15) {New word $w$};
  \node[anchor=west] at (5.5,-2.15) {$\beta+(1-\beta)\varepsilon=3/4$};
  \node[ampvariable] at (.625,-2.15) {$\lambda_{g_0}$};
  \node[ampvariable] at (1.875,-2.15) {$\lambda_{g_2g}$};
  \node[ampvariable] at (3.375,-2.15) {$\lambda_{g_1}$};
  \node[ampconstant] at (4.625,-2.15) {$g_3g'$};
  \draw[->] (2.625,-2.55) -- node[right,font=\footnotesize] {evaluate at $h$} (2.625,-3.02);
  \node[rowlabel] at (-.15,-3.4) {$w[h]$};
  \node[cell] at (.625,-3.4) {$g_0h$};
  \node[cell] at (1.875,-3.4) {$g_2gh$};
  \node[cell] at (3.375,-3.4) {$g_1h$};
  \node[cell] at (4.625,-3.4) {$g_3g'$};
  \node at (2.625,-4) {$T_{gh}(v_0[g^{-1}])\conc T_{g'}(v_1[h(g')^{-1}])$};
  \draw[->] (2.625,-4.25) -- node[right,font=\footnotesize,align=left]
    {same $\chi$-color by the choice of $v_0,v_1$} (2.625,-4.85);
  \node[rowlabel] at (-.15,-5.25) {$q_h$};
  \node[cell] at (.625,-5.25) {$g_0gh$};
  \node[cell] at (1.875,-5.25) {$g_2gh$};
  \node[cell] at (3.375,-5.25) {$g_1g'$};
  \node[cell] at (4.625,-5.25) {$g_3g'$};
  \node at (2.625,-5.85) {$q_h=T_{gh}(v_0[1_G])\conc T_{g'}(v_1[1_G])$};
\end{tikzpicture}
\caption{Density amplification. The substitution $T_{\lambda_g}$
turns $g_2$ into $\lambda_{g_2g}$.
By \eqref{eq:amplification-substitution} and the choice of the inner words
for $\widehat\chi$,
$\chi(w[h])=\chi(q_h)$. The latter is the outer color of
$u[h]=(gh,g')$ and is independent of $h$ by the choice of $u$.}
\label{fig:amplification}
\end{figure}

Color $G^m$ by
\[
 (g_i)_{i<m}\longmapsto
 \chi(T_{g_0}(v_0[1_G])\conc\cdots\conc T_{g_{m-1}}(v_{m-1}[1_G]))
\]
and let
$u\in\Var(G,m,\beta)$ be monochromatic. Put
\[
 w=T_{u(0)}(v_0)\conc\cdots\conc T_{u(m-1)}(v_{m-1})
\]
(Figure~\ref{fig:amplification}).
The new $G$-variable word retains every inner variable, and
every inner constant in a variable outer position becomes a variable.
Its density is therefore $\varepsilon+(1-\varepsilon)\beta$.
Applying \eqref{eq:amplification-substitution} with $a=u(i)$ and $b=u[h](i)$
and using the choice of the inner words, we get
\[
 \chi(w[h])=\chi((T_{u[h](i)}(v_i[1_G]))_{i<m}).
\]
The right-hand side is independent of $h$ by the choice of $u$.
\end{proof}

\begin{proof}[Proof of Theorem~\ref{thm:dense}]
By Corollary~\ref{cor:positive} the regular action of $G$
is good at some $\varepsilon>0$. Starting at $\beta=\varepsilon$,
repeated application of Lemma~\ref{lem:match} with the same
$\varepsilon$ gives the densities $1-(1-\varepsilon)^j$,
$j\ge1$. If there are $q$ orbits on $A$, transfer and unions in
Corollary~\ref{cor:joins} give the density
$\gamma=(1-(1-\varepsilon)^j)^q$. Choose $j$ so that
\[
             (1-\gamma)(|A|+|G|+1)<1-\alpha.
\]

Let $L$ be the length obtained for $\gamma$, one word and $\ell$
colors. For $u\in A^L$ let $S(u)$ be the concatenation of the
words $gu$, $g\in G$, in a fixed order. Its length is $D=|G|L$.
For a variable word $v$ use $\lambda_{gh}$ in place of
$\lambda_h$ in the $g$-block. Thus $S(v)[x]=S(v[x])$, and if
$v$ has $V=\gamma L$ variable positions, each formal symbol
$\lambda_g$ occurs exactly $V$ times in $S(v)$.

The point is that we can count the constants of $S(v)$ from
\emph{any one evaluation}. Indeed, if $c_a$ counts the constant
occurrences of $a$ in $S(v)$, then
\[
 \operatorname{cont}(S(v[x]))(a)=c_a+V\,|\{g\in G:gx=a\}|.
\]
As $c_a\le(1-\gamma)D<V$, the remainder modulo $V$ is $c_a$.

Write $\alpha/\gamma=P/Q$ with integers $0<P<Q$, and set
$M=(k+1)|A|$, $N=MQD$. Given $\chi:A^N\to\ell$ and $z\in A^k$,
color $u\in A^L$ as follows. Let $r_a$ be the remainder of
$\operatorname{cont}(S(u))(a)$ modulo $V$. If possible, extend
$z$ to a word $z'$ of length $N-MPD$ with
\[
                n_a=\frac{(1-\alpha)N}{|A|}-MP r_a
\]
copies of each $a$, listing the added letters in a fixed order.
Use the color under $\chi$ of $z'$ followed by $MP$ copies of
$S(u)$. If no such extension exists, use any color.

Choose $v\in\Var(G,L,\gamma)$ whose evaluations have constant
color on each orbit for this coloring. For $u=v[x]$ we have
$r_a=c_a$ independently of $x$. Thus $\sum_a n_a=N-MPD$.
Each $n_a$ is positive since $c_a\le(1-\gamma)D<(1-\alpha)D/|A|$,
and is a multiple of $k+1$ since $\alpha QD=P\gamma D$ is an
integer. Hence the same $z'$ works for every $x$. The word
\[
 w=z'\conc\underbrace{S(v)\conc\cdots\conc S(v)}_{MP\text{ copies}}
\]
has the required colors and constant counts, and each
$\lambda_g$ occurs $MPV=\alpha N/|G|$ times.
\end{proof}

\section{Proof of the homogeneous dual Ramsey theorem}\label{sec:equipartition-proof}

\subsection{The partite lemma}

\begin{lemma}[Partite lemma]\label{lem:focus}
\leanverifiedat{Equipartitions/Partite.lean}{87-L304}{Partite lemma, using the full-block residue construction}
Let $1\le k\le d\le n$ and $\ell\ge1$. There is a multiple $N$
of $n$ such that for every coloring $\chi:k^N\to\ell$ there is a
surjection $\pi:N\to n$ satisfying
\[
 \pi(i)=i\quad(i<d),\qquad
 |\pi^{-1}(i)|=N/n\quad(i<n).
\]
Moreover, whenever $x,x'\in k^n$ satisfy
\[
 \operatorname{cont}(x)=\operatorname{cont}(x'),\qquad
 x\restriction d=x'\restriction d,\qquad \{x(i):i<d\}=k,
\]
we have
$\chi(x\circ\pi)=\chi(x'\circ\pi)$.
\end{lemma}

\begin{proof}
If $d=n$, take $N=n$ and $\pi=\id$. Otherwise put $m=n-d$.
Let $G=S_m$ act on the alphabet $A=d^m$ by permuting coordinates,
and put $\alpha=(m+1)/(m+2)$. Let $M$ be the length given by
Theorem~\ref{thm:dense} for $\ell^{k^d}$ colors, density $\alpha$
and prefix length zero. A word in $\Var(G,M,\alpha)$
has $M_1=\alpha M$ variable positions and $M_0=(1-\alpha)M$
constant positions. Thus $M_1=(m+1)M_0>mM_0$. Put $N=nM_1$.

Given $\chi:k^N\to\ell$, define an auxiliary coloring $\chi':A^M\rightarrow \ell^{k^d}$
of $A^M$ with vector colors, one coordinate for each map $f:d\to k$.
Identify each $v\in A^M$ with the concatenation of its blocks,
a word of length $mM$ over $d$. For every $i<d$ let $r_i(v)$ be
the least nonnegative residue of $\operatorname{cont}(v)(i)$
modulo $M_1$. If $\sum_{i<d}r_i(v)\ne mM_0$, let $\chi'(v)$ be arbitrary.
Otherwise let $z_v$ be the word beginning with $0,\ldots,d-1$
and containing exactly $M_1-r_i(v)$ copies of each $i<d$, with
the remaining letters listed in increasing order.
Since $r_i(v)<M_1$, every letter occurs in $z_v$, and
$|z_v\conc v|=dM_1-mM_0+mM=N$. Put
\[
 \chi'(v)=\bigl(\chi(f\circ(z_v\conc v))\bigr)_{f\in k^d}.
\]

Let $w\in\Var(G,M,\alpha)$ be the word given by
Theorem~\ref{thm:dense} for $\chi'$, and let $c\in d^{mM_0}$
be the concatenation of its constant blocks. Every variable
block of $w[u]$, for $u\in A=d^m$, is a permutation of $u$. Hence
\[
 \operatorname{cont}(w[u])=\operatorname{cont}(c)
                            +M_1\operatorname{cont}(u).
\]
Since $|c|<M_1$, we have $r_i(w[u])=\operatorname{cont}(c)(i)$
for every $i<d$. In particular, the sum of these residues is
$mM_0$ and the word $z=z_{w[u]}$ is the same for every $u$.

Define $\pi:N\to n$ by
\[
 \pi=z\conc b_0\conc\cdots\conc b_{M-1},\qquad
 b_i=\begin{cases}
  w(i),& w(i)\in d^m,\\
  (d+\sigma^{-1}(j))_{j<m},& w(i)=\lambda_\sigma.
 \end{cases}
\]
Each letter in $d$ occurs exactly $M_1$ times in $z\conc c$,
and each letter in $n\setminus d$ occurs once in each variable
block. Thus $\pi$ is uniform and fixes $d$ pointwise.

Let $x,x'\in k^n$ satisfy the assumptions of the lemma and write
$f=x\restriction d=x'\restriction d$. Since $f:d\to k$ is
surjective, choose a right inverse $s:k\to d$ of $f$. For
$t\in\{x,x'\}$ define $u_t\in d^m$ by $u_t(j)=s(t(d+j))$
for $j<m$. The definition of $\pi$ gives
\[
 t\circ\pi=f\circ(z\conc w[u_t]).
\]
The tails of $x$ and $x'$ have the same content, and consequently
$u_x$ and $u_{x'}$ lie in the same $G$-orbit. Therefore
$\chi'(w[u_x])=\chi'(w[u_{x'}])$. The equality of their
$f$-coordinates gives $\chi(x\circ\pi)=\chi(x'\circ\pi)$.
\end{proof}

\subsection{Proof by the partite construction}\label{sec:partite-proof}

\begin{proof}[Proof of Theorem~\ref{thm:main}]
Choose $d\ge m$ by Fact~\ref{fact:dual-ramsey} for $k$ and $m$
classes and $\ell$ colors, and require $d\ge2$. Put $n=dm$ and
take $N$ from Lemma~\ref{lem:focus} for $k,d,n,\ell$. Thus $N$ is a
multiple of $m$ and $N\ge n>m$.

Given $\chi:\Hq_k(N)\to\ell$, color each word in $k^N$ by the
color of its kernel if the kernel is an equipartition into $k$
classes, and arbitrarily otherwise. Apply Lemma~\ref{lem:focus}
to obtain a uniform surjection $\pi:N\to n$ fixing $d$ pointwise.
For every $F_0\in\Eq_k(d)$ extend $e_{F_0}$ to a word $x\in k^n$
in which each letter occurs exactly $n/k$ times. Such an
extension exists since $n/k\ge d$. Define
\[
 \bar\chi(F_0)=\chi(\ker(x\circ\pi)).
\]
Uniformity ensures that the kernel is an equipartition, and
Lemma~\ref{lem:focus} makes its color independent of the extension.
By the choice of $d$, there is $E_0\in\Eq_m(d)$ such that
$\Eq_k(d)\restriction E_0$ is monochromatic for $\bar\chi$.

Extend $e_{E_0}$ to a word $v\in m^n$ in which each letter occurs
exactly $d$ times, and put $E=\ker(v\circ\pi)$. Then
$E\in\Hq_m(N)$ and $E\restriction d=E_0$.
Let $F\in\Hq_k(N)\restriction E$. There is a surjection
$f:m\to k$ with $e_F=f\circ v\circ\pi$. Every class of $F$
meets $d$, so $f\circ v$ extends $e_{F\restriction d}$.
Moreover, since $F$ is an equipartition and $\pi$ is uniform,
each letter of $f\circ v$ occurs exactly $n/k$ times.
Hence $\chi(F)=\bar\chi(F\restriction d)$, which does not
depend on the choice of $F$.
\end{proof}

\section*{Conclusion}
In \cite[Problem~7.4]{KST}, Kechris, Soki\'c and Todor\v cevi\'c
also ask whether $N$ in Theorem~\ref{thm:main} can be chosen to be
a power of two whenever $k$ and $m$ are powers of two.
This is equivalent to the Ramsey property for the classes of dyadic
measure algebras considered in Problems~1.2 and~5.2 of \cite{KST}.
The answer is negative.

\begin{observation}\label{obs:dyadic}
\leanverifiedat{Equipartitions/Obstruction.lean}{303-L311}{Three-colour divisibility obstruction}
For $k=4$, $m=8$ and $\ell=3$, the integer $N$ in
Theorem~\ref{thm:main} must be divisible by three.
\end{observation}
\begin{proof}
Write $N=8r$. Color a $4$-equipartition $(A_0,A_1,A_2,A_3)$,
with the classes listed in order of their least elements,
by the number modulo three of triples $x_0<x_1<x_2$ with
$x_i\in A_i$.

Let $C_0,C_1,C_2,L_0,\ldots,L_4$ be the classes of an
$8$-equipartition, again in order of their least elements.
Consider the $60$ coarsenings obtained by pairing each $C_i$
with a different $L_j$ and merging the remaining two $L_j$'s.
In each coarsening the first three classes are those containing
$C_0,C_1,C_2$, in that order. Suppose that all $60$ coarsenings
have the same color. Then the sum of their colors is zero modulo three.

Fix a triple $x_0<x_1<x_2$ counted at least once in this sum.
Whenever $x_i\in L_j$, we must pair $L_j$ with $C_i$.
The remaining pairs can be chosen freely. Thus if zero, one or
two of the points lie in the $L_j$'s, the triple is counted
$60$, $12$ or $3$ times, respectively.

Only triples meeting three distinct $L_j$'s can therefore
contribute to the sum modulo three. Each such triple is counted
exactly once, by pairing the class containing $x_i$ with $C_i$
for each $i$. Hence
\[
    0\equiv\binom{5}{3}r^3\equiv r\pmod{3}.\qedhere
\]
\end{proof}

Every naturally ordered finite dyadic measure algebra embeds into
a homogeneous one with $2^t$ atoms for some $t\ge3$
\cite[Proposition~5.1]{KST}. Pulling back the coloring from the proof
shows that the homogeneous algebras with four and eight atoms
witness the failure of the Ramsey property for the naturally ordered class.

\subsection*{Bounds}
Both theorems admit primitive recursive upper bounds on $N$.
For Theorem~\ref{thm:dense} the parameters are $|G|$, $|A|$, $k$,
$\ell$ and the numerator and denominator of $\alpha$. In adapting
Shelah's proof of the Hales--Jewett theorem \cite[Section~1]{Shelah},
we estimate the lengths for products of words directly throughout
the induction, including the density amplification in Lemma~\ref{lem:match}.
For Theorem~\ref{thm:main} we also need a bound on $d$ in
Fact~\ref{fact:dual-ramsey}, which follows from Shelah's bound for
the Graham--Rothschild numbers \cite[Theorem~2.2]{Shelah}.
We will give the details in a follow-up paper.

\medskip

A few hours before submitting this manuscript to
arXiv, we learned of an independent announcement of a proof of
Theorem~\ref{thm:main} by Bourneuf, Kiladjian and Thomass\'e~\cite{BKT}.

\section*{AI statement}
% The Soki\'c--Todor\v cevi\'c draft circulated by June 2022; we cite
% the September 2025 version in the mathematical discussion above.
The third and fourth authors have been working on a partite-construction
proof of the homogeneous dual Ramsey theorem since at least 2022
(see~\cite{ST}). The proof of the partite lemma
(Lemma~\ref{lem:focus}) presented here is the outcome of a human
collaboration involving intense and iterative use of AI (ChatGPT, up to
GPT-6.2 Astra), which identified the connection with the letter-splitting
argument in the recent paper of P\'alv\"olgyi~\cite[Section~3]{Palvolgyi}.
The authors isolated the statement of
Theorem~\ref{thm:dense} and organized its proof along the lines of
Shelah's proof of the Hales--Jewett theorem~\cite{Shelah}.
AI (ChatGPT and Google Gemini Carbon) was also used in drafting and
editing the manuscript.

ChatGPT was also used to assist with the Lean formalization of the main
statements and proofs from this paper. The code is available at
\url{https://github.com/janhubicka/lean-equipartitions}.
\ifshowvalidation
Green marks link to machine-checked statements and proof stages in the
\href{\leanrepo/tree/\leancommit}{Lean companion}.
\fi

We take full responsibility for the paper and are proud of it.

\end{document}